\documentclass[a4paper,11pt]{amsart}
\usepackage[utf8]{inputenc}
\usepackage[T1]{fontenc}
\usepackage{lmodern}
\usepackage{amsmath,amssymb,amsthm}
\usepackage{enumitem}
\usepackage{microtype}
\usepackage[colorlinks=true,linkcolor=blue,citecolor=blue,urlcolor=blue]{hyperref}
\hypersetup{pdftitle={Semi-continuous invariants and rigidity in varieties of algebras},
pdfauthor={Josefina Barrionuevo, Diego Sulca, Paulo Tirao}}
\newcommand{\K}{\mathbb K}
\newcommand{\X}{\mathcal X}
\newcommand{\A}{\mathcal A}
\newcommand{\F}{\mathcal F}
\newcommand{\Oorb}{\mathcal O}
\newcommand{\Lie}{\mathcal L}
\newcommand{\Leib}{\mathcal{LE}}

\newcommand{\Nil}{\mathcal N}
\newcommand{\Hom}{\operatorname{Hom}}
\newcommand{\Der}{\operatorname{Der}}
\newcommand{\Inn}{\operatorname{Inn}}
\newcommand{\End}{\operatorname{End}}
\newcommand{\GL}{\operatorname{GL}}
\newcommand{\rank}{\operatorname{rank}}
\newcommand{\nullity}{\operatorname{null}}
\newcommand{\im}{\operatorname{Im}}
\newcommand{\kerop}{\operatorname{Ker}}
\newcommand{\ad}{\operatorname{ad}}
\newcommand{\hm}{\mathfrak h}

\newtheorem{theorem}{Theorem}[section]
\newtheorem{proposition}[theorem]{Proposition}
\newtheorem{corollary}[theorem]{Corollary}
\newtheorem{lemma}[theorem]{Lemma}
\theoremstyle{definition}
\newtheorem{definition}[theorem]{Definition}
\newtheorem{example}[theorem]{Example}
\theoremstyle{remark}
\newtheorem{remark}[theorem]{Remark}
\numberwithin{equation}{section}

\begin{document}

\title[Semi-continuous invariants and rigidity]{Semi-continuous invariants and rigidity in varieties of algebras}
\author{Josefina Barrionuevo}
\address[Josefina Barrionuevo]{FaMAF--CIEM, Universidad Nacional de C\'ordoba--CONICET, C\'ordoba, Argentina}
\email{josefinabarrionuevo22@unc.edu.ar}
\author{Diego Sulca}
\address[Diego Sulca]{FaMAF--CIEM, Universidad Nacional de C\'ordoba--CONICET, C\'ordoba, Argentina}
\email{diego.a.sulca@unc.edu.ar}
\author{Paulo Tirao}
\address[Paulo Tirao]{FaMAF--CIEM, Universidad Nacional de C\'ordoba--CONICET, C\'ordoba, Argentina}
\address[Paulo Tirao]{Guangdong Technion--Israel Institute of Technology, Shantou, China}
\email{paulotirao@unc.edu.ar}
\date{November 30, 2026}
\subjclass[2020]{Primary 17B30; Secondary 14L30, 16G20, 17B40, 17B56}
\keywords{Algebraic varieties of algebra structures, degenerations, semi-continuous invariants, rigidity, nilpotent Lie algebras, truncated quiver algebras, structure-preserving derivations, symplectic Lie algebras}

\begin{abstract}
We study rigidity of algebra structures through semi-continuous invariants.
Subtracting orbit dimension from an upper semi-continuous invariant gives
a function that strictly increases under proper degeneration. Its local
minima are deg-rigid: they cannot be proper degenerations. We prove rigidity
when they lie in an invariant
open subset consisting of finitely many orbits. For relatively free
nilpotent algebras, rank conditions describe the open orbits explicitly.
For relatively free algebras in classes defined by multilinear identities,
splitting extensions gives relative second-cohomology vanishing.
Both arguments apply to truncated quiver algebras for every finite quiver,
with the vertex algebra, its bimodule structure on the augmentation ideal,
the augmentation, and the nilpotency bound fixed. Applications also include
the classical cohomological rigidity criteria, their symplectic analogue,
rigidity of semisimple Leibniz algebras,
and rigidity of Heisenberg algebras.
\end{abstract}
\maketitle
\enlargethispage{2pt}

\section{Introduction}

Unless otherwise stated, $\K$ is an algebraically closed field of
characteristic zero. Let $V$ be an $n$-dimensional $\K$-vector space.
Polynomial identities define varieties of algebra structures on $V$,
on which $\GL(V)$ acts by change of basis. If an additional structure
is fixed, the acting group is a closed subgroup of $\GL(V)$. Throughout the
paper, rigidity means that the orbit is Zariski open in the specified
variety.

Dimensions of product spaces, centers, derivations, and cocycle spaces
are ranks or nullities of matrices depending polynomially on an algebra
law. Their semi-continuity gives necessary conditions for degeneration.
We relate these invariants to infinitesimal deformations and universal
properties of algebras. This yields a unified approach to several
rigidity criteria and explicit descriptions of open orbits.

The general construction applies to a connected affine algebraic group
$G$ acting on an affine variety $\X$.
If $f$ is an upper semi-continuous,
integer-valued $G$-invariant function, then
\[
 \mu\longmapsto f(\mu)-\dim(G\cdot\mu)
\]
is upper semi-continuous and strictly increases under proper degeneration.
A numerical invariant with this property will be called a
{\em strict invariant}.
Every point at which this function has a local minimum is \emph{deg-rigid}:
it cannot be a proper degeneration of another point. Deg-rigidity implies
rigidity when the point
lies in a $G$-invariant open subset consisting of finitely many orbits
(Theorems~\ref{thm:localmin} and~\ref{thm:finiteorbit}).

\medskip

Now let $I$ be a not necessarily radical ideal of polynomial equations
defining a variety $\X$ of algebra structures on $V$.
Let $G\subseteq\GL(V)$ be a connected closed subgroup such that $I$ is
$G$-stable. Let
$H^2_{I,G}(\mu)=Z_I^2(\mu)/B_G^2(\mu)$
be the space of solutions of the linearized equations modulo infinitesimal
changes of basis induced by $G$ (see \eqref{eq:relativeH2}).
The numerical function $\dim H^2_{I,G}(\mu)$ is an upper semi-continuous
strict invariant (Proposition~\ref{prop:H2strict}).
Hence, $H^2_{I,G}(\mu)=0$ gives deg-rigidity.
Moreover, for each $c$, the set
\[
 \{\mu\in\X:
 \dim Z_I^2(\mu)=\dim B_G^2(\mu)=c\}
\]
is open and consists of finitely many $G$-orbits.
The finite-orbit criterion then gives rigidity
(Theorem~\ref{thm:relativeH2}).

Our invariant criterion provides an alternative proof of the classical
$H^2=0\Rightarrow \text{rigidity}$ \cite{Gers,NR} for Lie, associative,
commutative associative, and Leibniz algebras, as well as its analogue
for Lie brackets compatible with a fixed symplectic form. Kaygun
\cite{Kaygun} gives a more geometric treatment through incidence varieties.

In the case of Leibniz algebras, Feldvoss--Wagemann
\cite[Corollary~4.7]{FW} proved that semisimple Leibniz
algebras are rigid by showing that $HL^2(\mu,\mu)=0$.
We give another proof using first cohomology.
We first show that the semisimple locus is open and consists
of finitely many orbits. We then prove that
$\dim HL^1(\mu,\mu)$ is locally constant on this locus.
Since this dimension is a strict invariant, every semisimple
law is deg-rigid. The finite-orbit criterion
(Theorem~\ref{thm:finiteorbit}) then gives rigidity
(Theorem~\ref{thm:semisimple}).

\medskip

Universal properties give explicit descriptions of open orbits. If $F$
is free on $m$ generators relative to a variety $\A$ of nilpotent laws
on $V$, then
\[
 \Oorb(F)=\{\mu\in\A:\dim(V/\mu(V,V))\leq m\}
\]
by Theorem~\ref{thm:free}. The proof uses the universal property and
semi-continuity of rank. For a relatively free algebra in a class defined by multilinear identities, a cocycle satisfying the linearized identities defines a square-zero extension in that class, and freeness splits the extension. This gives relative
second-cohomology vanishing (Proposition~\ref{prop:free-relativeH2}).
These arguments apply to Lie, associative, and commutative associative
algebras. For free nilpotent Lie algebras, the rigidity and vanishing
conclusions recover results of \cite{BPZ,BST}; the precise comparison
is given in Section~\ref{subsec:free-nilpotent}.

For truncated quiver algebras, componentwise ranks describe the open
orbit and the extension argument gives relative infinitesimal vanishing
(Proposition~\ref{prop:quiver-rigidity} and Corollary~\ref{cor:quiver-H2}).
These conclusions hold for every finite quiver, with the vertex algebra,
its bimodule structure on the augmentation ideal, the augmentation, and
the nilpotency bound fixed. The restrictions distinguish this problem
from unrestricted rigidity studied in \cite{Cibils,CT}.
For example, truncated tensor algebras satisfy the relative conclusions
although their ordinary second Hochschild cohomology is nonzero
\cite{ACT}. We also give a deformation exhibiting them as proper
degenerations when the nilpotency bound is removed.

\medskip

Sections~\ref{sec:semi} and~\ref{sec:degrigid} develop the invariant
and finite-orbit criteria. Section~\ref{sec:algebra} applies them to
infinitesimal deformations, Section~\ref{sec:leibniz} to Leibniz
algebras, and Section~\ref{sec:examples} to relatively free algebras,
truncated quiver algebras, and Heisenberg Lie algebras.

\section{Semi-continuity and degenerations}\label{sec:semi}

Throughout Sections~\ref{sec:semi} and \ref{sec:degrigid}, let $G$
be a connected affine algebraic group acting on an affine
variety $\X$. We do not assume that $\X$ is irreducible. We write
$\Oorb(\mu)=G\cdot\mu$ for the orbit of $\mu$.
Orbits are smooth, irreducible, locally closed subvarieties; in
particular, each orbit is open in its closure; see
\cite[Proposition~1.11]{Brion}.

\begin{definition}
A point $\mu\in\X$ is \emph{rigid (relative to $G$) in $\X$} if $\Oorb(\mu)$
is open in $\X$. A point $\nu\in\X$ is a \emph{proper degeneration}
of $\mu$ if
\[
\nu\in\overline{\Oorb(\mu)}\setminus\Oorb(\mu).
\]
\end{definition}

Since the boundary of an orbit is a union of orbits of strictly
smaller dimension, a proper degeneration $\mu\rightsquigarrow\nu$
satisfies
\begin{equation}\label{eq:orbitdrop}
\dim\Oorb(\mu)>\dim\Oorb(\nu).
\end{equation}

We work with integer-valued invariants, sufficient for the
applications and convenient for formulating local extrema.

\begin{definition}
A function $f:\X\to\mathbb Z$ is \emph{upper semi-continuous}
if $\{\mu:f(\mu)\geq c\}$ is closed for every integer $c$.
It is \emph{lower semi-continuous} if
$\{\mu:f(\mu)\leq c\}$ is closed for every integer $c$.
It is $G$-\emph{invariant} if it is constant on each $G$-orbit.
\end{definition}

Ranks and nullities provide the semi-continuous functions used in
the applications below.

\begin{proposition}\label{prop:rank-null}
Let $E,F$ be finite-dimensional vector spaces and let
$\Phi:\X\to\Hom(E,F)$ be a morphism of varieties.
Then
\[
\mu\longmapsto\rank\Phi(\mu)
\quad\text{is lower semi-continuous,}
\]
while
\[
\mu\longmapsto\nullity\Phi(\mu)
\quad\text{is upper semi-continuous.}
\]
If these ranks and nullities are constant along orbits, they are
also $G$-invariant.
\end{proposition}

\begin{proof}
The condition $\rank\Phi(\mu)\leq r$ is expressed by the
vanishing of all $(r+1)\times(r+1)$ minors of the matrix of
$\Phi(\mu)$. It therefore defines a closed subset of $\X$.
This proves lower semi-continuity of the rank. Since
$\nullity\Phi(\mu)=\dim E-\rank\Phi(\mu)$, the second assertion
follows.
\end{proof}

\begin{lemma}\label{lem:degineq}
Suppose $\nu\in\overline{\Oorb(\mu)}$. If $f$ is
$G$-invariant and upper semi-continuous, then
$f(\mu)\leq f(\nu)$. If $f$ is $G$-invariant and lower
semi-continuous, then $f(\mu)\geq f(\nu)$.
\end{lemma}
\begin{proof}
For an upper semi-continuous $f$, the closed subset
$\{\lambda:f(\lambda)\geq f(\mu)\}$ contains
$\Oorb(\mu)$ and hence its closure. The other case is dual.
\end{proof}

\begin{proposition}\label{prop:orbitdimension}
The $G$-invariant function $\mu\mapsto\dim\Oorb(\mu)$ is
lower semi-continuous and strictly decreases under any proper
degeneration.
\end{proposition}
\begin{proof}
The dimension of the stabilizer $G_\mu$ is upper
semi-continuous for an algebraic group action
\cite[Lemma~1.14]{Brion}. Hence
$\dim\Oorb(\mu)=\dim G-\dim G_\mu$ is lower
semi-continuous. The strict inequality follows from
\eqref{eq:orbitdrop}.
\end{proof}

\begin{remark}\label{rem:unique-extremum}
If an upper semi-continuous integer-valued invariant $f$ has
minimum $c$, then $\{f=c\}=\{f<c+1\}$ is open. Thus, if
$f$ attains its minimum on exactly one orbit, any point of that orbit is rigid.
The same holds for the maximum of a lower semi-continuous invariant.
\end{remark}

\section{From deg-rigidity to rigidity}\label{sec:degrigid}

\begin{definition}\label{def:degrigid}
A point $\nu\in\X$ is \emph{deg-rigid in $\X$} if
\[
\nu\in\overline{\Oorb(\mu)}\quad\Longrightarrow\quad
\nu\in\Oorb(\mu)
\qquad\text{for all }\mu\in\X.
\]
Equivalently, $\nu$ is not a proper degeneration of any point
of $\X$.
\end{definition}

Every rigid point is deg-rigid: if an open orbit contained
$\nu\in\overline{\Oorb(\mu)}$, then it would intersect
$\Oorb(\mu)$, and the two orbits would coincide.

\begin{definition}
A $G$-invariant function $f:\X\to\mathbb Z$ is
\emph{strictly upper semi-continuous} if it is upper
semi-continuous and
\(f(\mu)<f(\nu)\)
whenever $\nu$ is a proper degeneration of $\mu$.
Here strictness refers to proper degenerations.
Strict lower semi-continuity is defined by reversing the
inequality.
\end{definition}

The orbit dimension allows us to construct strict invariants from
semi-continuous ones.

\begin{proposition}\label{prop:construct}
If $f:\X\to\mathbb Z$ is a $G$-invariant upper
semi-continuous function, then
\[
F(\mu)=f(\mu)-\dim\Oorb(\mu)
\]
is a strictly upper semi-continuous $G$-invariant function.
Dually, if $g$ is lower semi-continuous and invariant, then
$g(\mu)+\dim\Oorb(\mu)$ is strictly lower semi-continuous.
\end{proposition}
\begin{proof}
The negative of the orbit-dimension function is upper
semi-continuous. Thus $F$ is upper semi-continuous.
If $\mu$ degenerates properly to $\nu$, then
$f(\mu)\leq f(\nu)$ by Lemma~\ref{lem:degineq}, whereas
$\dim\Oorb(\mu)>\dim\Oorb(\nu)$.
Consequently $F(\mu)<F(\nu)$. The second assertion is dual.
\end{proof}

We say that $f$ has a \emph{local minimum} at $\nu$ if there
is an open neighborhood $U$ of $\nu$ such that
$f(\nu)\leq f(\lambda)$ for every $\lambda\in U$.
Local maxima are defined similarly.

\begin{theorem}\label{thm:localmin}
Let $f:\X\to\mathbb Z$ be a strictly upper
semi-continuous $G$-invariant function. If $f$ has a local
minimum at $\nu$, then $\nu$ is deg-rigid in $\X$.
Dually, a local maximum of a strictly lower semi-continuous
invariant is deg-rigid.
\end{theorem}
\begin{proof}
Suppose that $\nu$ is a proper degeneration of some $\mu$.
Choose an open neighborhood $U$ of $\nu$ on which $f$
is bounded below by $f(\nu)$. Since
$\nu\in\overline{\Oorb(\mu)}$, the intersection
$U\cap\Oorb(\mu)$ is nonempty. If
$\lambda\in U\cap\Oorb(\mu)$, invariance and strictness give
\[
f(\lambda)=f(\mu)<f(\nu),
\]
contradicting the choice of $U$. The lower semi-continuous
case is analogous.
\end{proof}

Deg-rigidity implies rigidity under the following finiteness
assumption.

\begin{theorem}\label{thm:finiteorbit}
Suppose that $U\subseteq\X$ is a $G$-invariant open subset
consisting of finitely many $G$-orbits. If $\nu\in U$ is
deg-rigid in $\X$, then $\nu$ is rigid in $\X$.
\end{theorem}
\begin{proof}
Write $U=\Oorb(\nu)\sqcup\Oorb(\mu_2)\sqcup\cdots
\sqcup\Oorb(\mu_s)$. Deg-rigidity implies that
$\Oorb(\nu)$ is disjoint from every
$\overline{\Oorb(\mu_i)}$ for $i\geq2$. Since $U$
contains only these orbits,
\[
\Oorb(\nu)=U\setminus\bigcup_{i=2}^{s}
\overline{\Oorb(\mu_i)}.
\]
The right-hand side is open in $\X$.
\end{proof}

\begin{corollary}\label{cor:two-stage}
Let $f$ be a strictly upper semi-continuous invariant.
If $f$ has a local minimum at $\nu$ and $\nu$ lies in
an open finite union of orbits, then $\nu$ is rigid.
\end{corollary}

Without the finiteness assumption, deg-rigidity need not imply rigidity.

\begin{example}\label{ex:scaling}
Let $G=\mathbb G_m$ act on $\mathbb A^2$ by
$t\cdot(x,y)=(tx,ty)$. Every nonzero point has an
orbit whose closure is its line through the origin; its only
proper degeneration is $(0,0)$. Thus all nonzero points are
deg-rigid. None of their one-dimensional orbits is open
in $\mathbb A^2$. The open set
$\mathbb A^2\setminus\{(0,0)\}$ contains infinitely many orbits.
\end{example}

\section{Relative infinitesimal rigidity for algebra structures}
\label{sec:algebra}

Let $V$ be an $n$-dimensional $\K$-vector space and set
$\mathcal V=\Hom(V\otimes V,V)$. The group $\GL(V)$ acts on
$\mathcal V$ by change of basis:
\[
 (g\cdot\mu)(x,y)=g\mu(g^{-1}x,g^{-1}y).
\]
Its orbits are the isomorphism classes of algebra structures on $V$,
and the stabilizer of $\mu$ is its automorphism group
$\operatorname{Aut}(\mu)$.

Let $G\subseteq\GL(V)$ be a connected closed algebraic subgroup
with Lie algebra $\mathfrak g$, and let $\X\subseteq\mathcal V$
be a closed $G$-stable subvariety. Rigidity and degeneration in $\X$
refer to the action of $G$.

\subsection{Compatible derivations}\label{subsec:special-der}

For $\mu\in\mathcal V$, let $\Der(\mu)$ be the space of all
$D\in\End(V)$ satisfying
\[
 D\mu(x,y)=\mu(Dx,y)+\mu(x,Dy)
 \qquad (x,y\in V).
\]
We call a derivation \emph{compatible with $G$} if it belongs to
$\mathfrak g$, and write
\[
 \Der_G(\mu)=\Der(\mu)\cap\mathfrak g.
\]
The stabilizer of $\mu$ in $G$ is
$G_\mu=G\cap\operatorname{Aut}(\mu)$. Differentiating the identity
$g\mu(x,y)=\mu(gx,gy)$ at the identity of $G$ gives
$\operatorname{Lie}(G_\mu)=\Der_G(\mu)$.

\begin{theorem}\label{thm:special-der}
The function $d_G:\X\longrightarrow\mathbb N_0$ defined by
\[
 d_G(\mu)=\dim\Der_G(\mu)
\]
is $G$-invariant and strictly upper semi-continuous. If $d_G$ has
a local minimum at $\nu$, then $\nu$ is deg-rigid in $\X$.
\end{theorem}

\begin{proof}
Since the characteristic is zero, $G_\mu$ is smooth. Hence
\[
 \dim\Der_G(\mu)=\dim G_\mu=\dim G-\dim(G\cdot\mu).
\]
By Proposition~\ref{prop:orbitdimension}, orbit dimension is
$G$-invariant, lower semi-continuous, and strictly decreases under
proper degeneration. The formula therefore gives the first assertion.
The second follows from Theorem~\ref{thm:localmin}.
\end{proof}

For use in the next subsection, we record the differential at the
identity of the orbit map $g\mapsto g\cdot\mu$. It is the linear map
$\delta^G_\mu:\mathfrak g\to\mathcal V$ given by
\begin{equation}\label{eq:relative-delta}
 \delta^G_\mu(D)(x,y)
 =D\mu(x,y)-\mu(Dx,y)-\mu(x,Dy).
\end{equation}
Its kernel is $\Der_G(\mu)$ and, since the characteristic is zero,
its image is $T_\mu(G\cdot\mu)$.

\begin{remark}\label{rem:tensor}
Let $T$ be a fixed tensor on $V$ and let
$G_T=\{g\in\GL(V):g\cdot T=T\}^{\circ}$. Then $\Der_{G_T}(\mu)$
consists of the derivations that preserve $T$ infinitesimally.
For example, $T$ may be an alternating or symmetric bilinear form,
a complex structure, or a volume form. One can likewise take $G$ to
be the subgroup preserving each homogeneous component of a fixed
grading. The full stabilizer of $T$ has the same Lie algebra as
$G_T$, although its orbits may differ. With $G=G_T$,
Theorem~\ref{thm:special-der} concerns degenerations under $G_T$.
\end{remark}

\subsection{Relative infinitesimal invariants}\label{subsec:inf-def}

Retain $G$, $\mathfrak g$, and the $G$-stable variety $\X$.
Let $I=(F_1,\ldots,F_r)$ be a $G$-stable ideal in the coordinate
ring of $\mathcal V$ whose common zero set is $\X$.
The chosen equations need not generate the full ideal of polynomials
vanishing on $\X$. Define their space of infinitesimal solutions by
\[
 Z_I^2(\mu)=\{\varphi\in\mathcal V:
 dF_j|_\mu(\varphi)=0\quad (1\leq j\leq r)\}.
\]
Define the infinitesimal directions coming from the chosen group,
and their quotient, by
\begin{equation}\label{eq:relativeH2}
 B_G^2(\mu)=\im\delta^G_\mu,
 \qquad H_{I,G}^2(\mu)=Z_I^2(\mu)/B_G^2(\mu).
\end{equation}
These spaces depend on the law $\mu$, the ideal $I$, and the group $G$.
The orbit is contained in $\X$, and each $F_j$ vanishes on $\X$.
Differentiating gives
\begin{equation}\label{eq:tan-inclusions}
 B_G^2(\mu)=T_\mu(G\cdot\mu)
 \subseteq T_\mu\X\subseteq Z_I^2(\mu).
\end{equation}
In particular, the quotient in \eqref{eq:relativeH2} is defined.

\begin{proposition}
\label{prop:H2strict}
The function
\[
 h_{I,G}(\mu)=\dim H_{I,G}^2(\mu)
 =\dim Z_I^2(\mu)-\dim(G\cdot\mu)
\]
is nonnegative, $G$-invariant, and strictly upper
semi-continuous on $\X$.
\end{proposition}
\begin{proof}
The space $Z_I^2(\mu)$ is the kernel of the Jacobian matrix
of $F_1,\ldots,F_r$ at $\mu$, so its dimension is upper
semi-continuous. Since $I$ is $G$-stable, change of basis
identifies $Z_I^2(\mu)$ with $Z_I^2(g\cdot\mu)$ for every $g\in G$.
Applying Proposition~\ref{prop:construct} to $\dim Z_I^2$ gives
the strict upper semi-continuity and invariance of $h_{I,G}$.
Nonnegativity follows from \eqref{eq:tan-inclusions}.
\end{proof}

\begin{corollary}
\label{cor:relative-localmin}
Let $\mu\in\X$. If either of the functions
\[
 \nu\longmapsto\dim\Der_G(\nu),\qquad
 \nu\longmapsto\dim H_{I,G}^2(\nu)
\]
attains a local minimum at $\mu$, then $\mu$ is deg-rigid
with respect to the action of $G$ on $\X$.
\end{corollary}
\begin{proof}
Both functions are strictly upper semi-continuous by
Theorem~\ref{thm:special-der} and
Proposition~\ref{prop:H2strict}. Apply
Theorem~\ref{thm:localmin}.
\end{proof}

A local minimum of $\dim H^2_{I,G}$ is also a local minimum
of $\dim\Der_G$. Indeed, put
$z(\nu)=\dim Z_I^2(\nu)$ and $d(\nu)=\dim\Der_G(\nu)$. Then
\[
 h_{I,G}(\nu)=z(\nu)+d(\nu)-\dim G.
\]
Both $z$ and $d$ are upper semi-continuous. If $h_{I,G}$ has a
local minimum at $\mu$, there is an open neighborhood on which
$z(\nu)\leq z(\mu)$, $d(\nu)\leq d(\mu)$, and
$h_{I,G}(\nu)\geq h_{I,G}(\mu)$. The displayed equality forces
$z$ and $d$ to be constant there. Thus a local minimum of
$\dim H_{I,G}^2$ implies a local minimum of $\dim\Der_G$.

The next theorem follows by combining
Corollary~\ref{cor:relative-localmin} with the finite-orbit
criterion. We prove the required finiteness directly.

\begin{theorem}
\label{thm:relativeH2}
Let $I$ be a $G$-stable ideal whose zero set is $\X$.
If $\mu_0\in\X$ satisfies $H_{I,G}^2(\mu_0)=0$, then $\mu_0$ is
rigid in $\X$ with respect to $G$.
\end{theorem}
\begin{proof}
\smallskip
\noindent\emph{Step 1: an invariant open neighborhood.}
Put $f(\mu)=\dim Z_I^2(\mu)$ and $g(\mu)=\dim\Oorb(\mu)$.
The first function is upper semi-continuous and the second is lower
semi-continuous. Both are invariant, and $g\leq f$ by
\eqref{eq:tan-inclusions}. Since $f(\mu_0)=g(\mu_0)$, write $c$
for their common value. Then
\[
 \F_c=\{\mu\in\X:f(\mu)\leq c,\ g(\mu)\geq c\}
\]
is an invariant open neighborhood of $\mu_0$. On $\F_c$ we have
$f=g=c$.

\smallskip
\noindent\emph{Step 2: finiteness of the orbits in $\F_c$.}
For every $\mu\in\F_c$, openness of $\F_c$ and
\eqref{eq:tan-inclusions} give
\begin{equation}\label{eq:Fc-dimchain}
 c=\dim\Oorb(\mu)\leq\dim_\mu\F_c
 \leq\dim T_\mu\F_c\leq\dim Z_I^2(\mu)=c.
\end{equation}
Thus $\F_c$ has dimension $c$. Each orbit closure in $\F_c$ is
irreducible, since $G$ is connected, and has dimension $c$.
It is therefore an irreducible component of $\F_c$. Each orbit is
open in its closure. Two distinct orbits cannot have the same closure,
since two nonempty open subsets of an irreducible variety meet. There are only finitely
many components, hence only finitely many orbits.

\smallskip
\noindent\emph{Step 3: from deg-rigidity to rigidity.}
The nonnegative invariant $\dim H_{I,G}^2$ attains its minimum
at $\mu_0$. Thus $\mu_0$ is deg-rigid in $\X$ by
Corollary~\ref{cor:relative-localmin}. Since $\F_c$ is an invariant
open neighborhood with finitely many orbits,
Theorem~\ref{thm:finiteorbit} gives rigidity.
\end{proof}

\begin{remark}\label{rem:star-proof}
One can also prove openness directly. Equation~\eqref{eq:Fc-dimchain}
shows that $\F_c$ is smooth of dimension $c$. Its irreducible
components are therefore open, and each orbit is open in its
closure, which is one of these components.

The direct argument at $\mu_0$ also works over an algebraically
closed field of positive characteristic. In that case one has
\[
 B_G^2(\mu_0)\subseteq T_{\mu_0}\Oorb(\mu_0)
 \subseteq T_{\mu_0}\X\subseteq Z_I^2(\mu_0).
\]
The first inclusion can be strict if the orbit map is inseparable.
When $H_{I,G}^2(\mu_0)=0$, however, all four spaces coincide.
Since the orbit is smooth, $\X$ is smooth at $\mu_0$ and has the
same local dimension as the orbit there. The orbit is then open
near $\mu_0$, and its $G$-translates show that it is open in $\X$.
\end{remark}

\subsection{Specializations: ordinary and symplectic structures}
\label{subsec:relative-apps}

For $G=\GL(V)$, we have
$\mathfrak g=\End(V)$, $\Der_G(\mu)=\Der(\mu)$ and
\[
 \dim(\GL(V)\cdot\mu)=n^2-\dim\Der(\mu).
\]
Thus $B_G^2(\mu)$ is the usual space of infinitesimal changes of
basis. Let $\Lie_n$ denote the variety of Lie algebra laws on $V$,
and write $H^2(\mu,\mu)$ for Chevalley--Eilenberg cohomology with
adjoint coefficients.

\begin{corollary}
\label{cor:LieCE}
On $\Lie_n$ the function $\mu\mapsto\dim H^2(\mu,\mu)$ is a strictly
upper semi-continuous $\GL(V)$-invariant. A local minimum gives
deg-rigidity. If $H^2(\mu,\mu)=0$, then $\mu$ is rigid in $\Lie_n$.
\end{corollary}
\begin{proof}
Let $I_{\mathrm{Lie}}$ be generated by the equations of alternation
and Jacobi. Their linearizations give the alternating
Chevalley--Eilenberg $2$-cocycles. Infinitesimal changes of basis
give the $2$-coboundaries, so
$H^2_{I_{\mathrm{Lie}},\GL(V)}(\mu)\cong H^2(\mu,\mu)$.
The assertions follow from Proposition~\ref{prop:H2strict},
Corollary~\ref{cor:relative-localmin}, and Theorem~\ref{thm:relativeH2}.
\end{proof}

Kaygun \cite{Kaygun} identifies the fiber of an incidence variety
over a Lie bracket $\mu$ with the adjoint $2$-cocycles and the tangent
space to the orbit of $\mu$ with the $2$-coboundaries. His construction
also gives the cocycle spaces for the three classes of algebras below.

We write $HH^2(A,A)$, $\operatorname{Harr}^2(A,A)$, and $HL^2(A,A)$
for the second Hochschild, Harrison, and Leibniz cohomology groups,
respectively, with coefficients in $A$.

\begin{corollary}\label{cor:classicalH2}
Let $A$ be an associative, commutative associative, or left Leibniz
algebra. If the corresponding second cohomology group vanishes,
then $A$ is rigid in the variety of laws of its class.
For associative laws, no unit is prescribed.
\end{corollary}
\begin{proof}
In each case take $G=\GL(V)$ and choose $I$ generated
by the defining algebra identities (including commutativity
when appropriate). The linearizations define the familiar
second cocycles: Hochschild for associative products,
the symmetric Harrison $2$-cocycles for commutative
associative products in characteristic zero \cite{Harrison}, and Leibniz
cocycles for left Leibniz products \cite{LP}. In each case the
linearized change-of-basis action is the corresponding
degree-one differential, up to sign. Consequently
$H_{I,G}^2(\mu)$ identifies with the indicated degree-two
cohomology, and Theorem~\ref{thm:relativeH2} applies.
Here Leibniz cohomology uses the left convention and the regular
adjoint bimodule.
\end{proof}

\begin{remark}
For any bilinear algebra, $\dim\mu(V,V)$ is lower
semi-continuous. For Lie algebras, $Z(\mu)=\kerop\ad_\mu$
and $\Inn(\mu)=\im\ad_\mu$, so their dimensions are upper
and lower semi-continuous, respectively. For associative algebras,
the center is the kernel of $x\mapsto L_x-R_x$ and has upper
semi-continuous dimension. Left and right annihilators are also
kernels of multiplication maps; for general nonassociative
algebras, they need not coincide with the center.
\end{remark}

We next take $G$ to be the group preserving a fixed symplectic form.

\begin{example}
\label{ex:symplectic}
Let $\dim V=2m$ and fix a nondegenerate alternating
form $\omega\in\Lambda^2V^*$. The space of symplectic
Lie laws with \emph{fixed} $\omega$ is the algebraic variety
\[
 \X_\omega=\{\mu\in\Hom(\Lambda^2V,V):
 \operatorname{Jac}(\mu)=0,\ d_\mu\omega=0\},
\]
where $d_\mu\omega=0$ means
\begin{equation}\label{eq:symplectic-closed}
 \omega(\mu(x,y),z)+\omega(\mu(y,z),x)
 +\omega(\mu(z,x),y)=0
 \quad(x,y,z\in V).
\end{equation}
The connected algebraic group
$G_\omega=\operatorname{Sp}(V,\omega)$ acts on $\X_\omega$.
Its Lie algebra is
\[
 \mathfrak{sp}(V,\omega)=\{D\in\End(V):
 \omega(Dx,y)+\omega(x,Dy)=0\}.
\]
Hence the compatible derivations are exactly
\[
 \Der_\omega(\mu)=\Der(\mu)\cap
 \mathfrak{sp}(V,\omega).
\]
By Theorem~\ref{thm:special-der}, their dimension is
strictly upper semi-continuous for proper degenerations
under $\operatorname{Sp}(V,\omega)$. Fern\'andez-Culma and
Rojas \cite{FCR} use the analogous invariant over $\mathbb R$
in their classification of four-dimensional symplectic Lie algebras.

Take $I_\omega$ to be the ideal generated by alternation,
Jacobi, and the fixed-form closedness conditions
\eqref{eq:symplectic-closed}. For $\varphi\in\Hom(\Lambda^2V,V)$, write
\[
 \begin{aligned}
 \Xi_\omega(\varphi)(x,y,z)
 ={}&\omega(\varphi(x,y),z)+\omega(\varphi(y,z),x)\\
 &+\omega(\varphi(z,x),y).
 \end{aligned}
\]
The linearized equations defining $\X_\omega$ have kernel
\begin{equation}\label{eq:Zsymplectic}
 Z_\omega^2(\mu)=\{\varphi\in\Hom(\Lambda^2V,V):
 d(\operatorname{Jac})|_\mu(\varphi)=0,\ \Xi_\omega(\varphi)=0\}.
\end{equation}
The infinitesimal orbit directions are
\[
 B_\omega^2(\mu)=\delta_\mu^{G_\omega}
 (\mathfrak{sp}(V,\omega)),
 \qquad H_\omega^2(\mu)=Z_\omega^2(\mu)/B_\omega^2(\mu).
\]
The quotient measures infinitesimal deformations preserving
both Jacobi and the closedness of the \emph{fixed} $\omega$,
modulo symplectic changes of basis. It is the case
$H^2_{I_\omega,G_\omega}(\mu)$ of \eqref{eq:relativeH2},
and need not agree with ordinary Chevalley--Eilenberg cohomology.
\end{example}

\begin{corollary}
\label{cor:symplecticH2}
With the notation of Example~\ref{ex:symplectic}, if
$H_\omega^2(\mu)=0$, then
$\operatorname{Sp}(V,\omega)\cdot\mu$ is open in
$\X_\omega$.
\end{corollary}
\begin{proof}
The defining ideal $I_\omega$ is invariant under
$G_\omega$, and \eqref{eq:Zsymplectic} and
\eqref{eq:relative-delta} give
$H_\omega^2(\mu)=H_{I_\omega,G_\omega}^2(\mu)$.
Apply Theorem~\ref{thm:relativeH2}.
\end{proof}

\begin{remark}
Changing $G$ may change the space $B_G^2(\mu)$, while adding
identities imposes further conditions on $Z_I^2(\mu)$.
Rigidity therefore refers to the specified group and variety.
In particular, rigidity under a nilpotency bound need not imply
rigidity without that bound, as the truncated tensor algebras
in Section~\ref{sec:examples} illustrate.
\end{remark}

\section{Leibniz and Lie algebras}\label{sec:leibniz}

Let $\dim V=n$ and $G=\GL(V)$. A bilinear product $\mu$ on $V$ is
a left Leibniz product if
\begin{equation}\label{eq:leibniz}
 \mu(x,\mu(y,z))=\mu(\mu(x,y),z)+\mu(y,\mu(x,z))
 \qquad (x,y,z\in V).
\end{equation}
It is a Lie bracket if, in addition, $\mu(x,x)=0$ for every $x\in V$.
We write $\Leib_n$ for the variety of left Leibniz products and
$\Lie_n\subseteq\Leib_n$ for its subvariety of Lie brackets.

\subsection{Derivations and first cohomology}
For $\mu\in\Leib_n$, define
$L_\mu:V\to\End(V)$ by $L_\mu(x)(y)=\mu(x,y)$.
Equation~\eqref{eq:leibniz} says exactly that each
$L_\mu(x)$ is a derivation:
\[
\im L_\mu\subseteq\Der(\mu).
\]

For the regular adjoint bimodule, the Leibniz $1$-cocycles are
derivations and the $1$-coboundaries are left multiplications:
the degree-zero differential sends $a\in V$ to $-L_\mu(a)$.
Thus the first Leibniz cohomology is
\[
 HL^1(\mu,\mu)=\Der(\mu)/\im L_\mu.
\]
\begin{theorem}\label{thm:leibniz}
On every closed $G$-invariant subvariety $\A\subseteq\Leib_n$, the
function $h(\mu)=\dim HL^1(\mu,\mu)$ is a strictly upper
semi-continuous $G$-invariant. Every point at which $h$ has a
local minimum is deg-rigid in $\A$.
\end{theorem}
\begin{proof}
We have $h(\mu)=\dim\Der(\mu)-\rank L_\mu$. The first term is a
strictly upper semi-continuous invariant by Theorem~\ref{thm:special-der}.
The rank of $L_\mu$ is unchanged by a change of basis and is lower
semi-continuous because the matrix entries are linear in $\mu$. Thus $h$ is upper
semi-continuous and strictly increases under proper degeneration.
The assertion about local minima follows from Theorem~\ref{thm:localmin}.
\end{proof}

\begin{corollary}\label{cor:Leibzero}
If $\mu\in\A$ satisfies $HL^1(\mu,\mu)=0$, or equivalently
$\im L_\mu=\Der(\mu)$, then $\mu$ is deg-rigid in $\A$.
\end{corollary}

For a Lie algebra, $L_\mu=\ad_\mu$. Thus $HL^1(\mu,\mu)$ identifies
with ordinary Lie algebra cohomology:
\[
 HL^1(\mu,\mu)\cong\Der(\mu)/\Inn(\mu)=H^1(\mu,\mu).
\]

\begin{corollary}\label{cor:LieH1}
The function $\mu\mapsto\dim H^1(\mu,\mu)$ is strictly
upper semi-continuous on every closed $G$-invariant
subvariety of $\Lie_n$. In particular, a Lie algebra with
$H^1(\mu,\mu)=0$ is deg-rigid there.
\end{corollary}

\begin{corollary}\label{cor:nilH1}
Suppose $n\geq2$ and $\mu$ is a nilpotent Lie algebra
of dimension $n$ with $\dim H^1(\mu,\mu)=2$.
Then $\mu$ is deg-rigid in the variety of nilpotent
$n$-dimensional Lie algebras.
\end{corollary}
\begin{proof}
By \cite[Theorem~2]{Dixmier},
$\dim H^1(\lambda,\lambda)\geq2$ for every nilpotent
Lie algebra $\lambda$ of dimension at least two: its adjoint
module contains the nonzero trivial submodule $Z(\lambda)$.
Thus the strict invariant in Corollary~\ref{cor:LieH1}
attains its global minimum at $\mu$.
\end{proof}

\subsection{Semisimple Leibniz algebras}

Feldvoss and Wagemann
\cite[Theorem~4.5(c) and Corollary~4.7]{FW}
prove that finite-dimensional semisimple Leibniz algebras are rigid
by showing that their second adjoint Leibniz cohomology vanishes.
We give another proof using first cohomology, openness of the
semisimple locus, and finiteness of its isomorphism classes.

We begin with the Lie case.
\begin{lemma}\label{lem:semisimple-Lie-open}
For each $k$, the semisimple laws form a $\GL_k(\K)$-invariant
open subset of $\Lie_k$.
\end{lemma}
\begin{proof}
The matrix of the Killing form
\[
 K_\lambda(x,y)
 =\operatorname{tr}(\ad_\lambda(x)\ad_\lambda(y))
\]
depends polynomially on $\lambda$. By Cartan's criterion,
$\lambda$ is semisimple if and only if $\det K_\lambda\ne0$.
\end{proof}

\begin{corollary}\label{cor:semisimple-Lie-rigid}
Every semisimple Lie algebra is rigid in the variety of
Lie algebra laws of its dimension.
\end{corollary}
\begin{proof}
The semisimple Lie locus is an invariant open subset
consisting of finitely many orbits.
By Whitehead's first lemma,
$H^1(\mathfrak g,\mathfrak g)=0$ for every semisimple
Lie algebra $\mathfrak g$.
Corollary~\ref{cor:LieH1} therefore gives deg-rigidity.
Theorem~\ref{thm:finiteorbit} then gives rigidity.
\end{proof}

For $\mu\in\Leib_n$, its Leibniz kernel is
\[
 \operatorname{Leib}(\mu)
 =\operatorname{span}\{\mu(x,x):x\in V\}.
\]
It is a two-sided ideal satisfying
$\mu(\operatorname{Leib}(\mu),V)=0$, and the quotient
\[
 \mathfrak g_\mu=(V,\mu)/\operatorname{Leib}(\mu)
\]
is a Lie algebra.
By polarization, $\operatorname{Leib}(\mu)$ is the image of
\[
 S_\mu:\operatorname{Sym}^2V\longrightarrow V,
 \qquad
 S_\mu(x\odot y)=\mu(x,y)+\mu(y,x).
\]
Since the entries of $S_\mu$ depend linearly on $\mu$,
the function $\mu\mapsto\dim\operatorname{Leib}(\mu)$ is
a lower semi-continuous invariant.

The Killing form of $\mu$ is
\[
 \kappa_\mu(x,y)
 =\operatorname{tr}(L_\mu(x)L_\mu(y)).
\]
Its radical satisfies
\[
 \operatorname{Leib}(\mu)\subseteq
 \operatorname{rad}(\kappa_\mu),
\]
since $L_\mu(\operatorname{Leib}(\mu))=0$.
Moreover, $\dim\operatorname{rad}(\kappa_\mu)$ is upper
semi-continuous, being the nullity of a matrix depending
polynomially on $\mu$.

\begin{lemma}\label{lem:Killing-strata-open}
For $0\leq c\leq n$, the subset
\[
 U_c=\{\mu\in\Leib_n:
 \dim\operatorname{Leib}(\mu)
 =\dim\operatorname{rad}(\kappa_\mu)=c\}
\]
is $G$-invariant and open in $\Leib_n$.
\end{lemma}
\begin{proof}
The inclusion
$\operatorname{Leib}(\mu)\subseteq\operatorname{rad}(\kappa_\mu)$
gives
\[
 U_c=
 \{\mu:\dim\operatorname{Leib}(\mu)\geq c\}
 \cap
 \{\mu:\dim\operatorname{rad}(\kappa_\mu)\leq c\}.
\]
Both sets are open and invariant.
\end{proof}

A finite-dimensional Leibniz algebra is \emph{semisimple} if
its solvable radical equals its Leibniz kernel.
Equivalently, its canonical Lie quotient is semisimple
\cite[Propositions~7.4 and~7.8]{Feldvoss}.
For a semisimple law $\mu$, one also has
\[
 \operatorname{rad}(\kappa_\mu)=\operatorname{Leib}(\mu)
\]
by \cite[Proposition~7.10]{Feldvoss}.
Thus every semisimple law belongs to one of the open subsets
$U_c$.

Let $\mathcal S_n$ denote the set of semisimple laws in $\Leib_n$,
and put
\[
 \mathcal S_{n,c}
 =\{\mu\in\mathcal S_n:
 \dim\operatorname{Leib}(\mu)=c\}.
\]
By the preceding observations,
\[
 \mathcal S_{n,c}
 =\{\mu\in U_c:\mathfrak g_\mu\text{ is semisimple}\},
 \qquad
 \mathcal S_n=\bigcup_{c=0}^{n}\mathcal S_{n,c}.
\]
\begin{proposition}\label{prop:semisimple-Leib-open}
The subsets $\mathcal S_{n,c}$ and $\mathcal S_n$ are open
in $\Leib_n$.
\end{proposition}
\begin{proof}
On $U_c$, the maps $S_\mu$ have constant rank $c$.
Their images form a vector subbundle $\mathcal I$ of
$U_c\times V$, with fiber $\operatorname{Leib}(\mu)$ at $\mu$.
The quotient bundle
\[
 \mathcal Q=(U_c\times V)/\mathcal I
\]
has rank $n-c$.
Since $\operatorname{Leib}(\mu)$ is an ideal for every $\mu$,
the multiplication descends to a morphism of vector bundles
\[
 \mathcal Q\otimes\mathcal Q\longrightarrow\mathcal Q,
\]
whose fibers are Lie brackets.

On an open subset $W\subseteq U_c$ trivializing $\mathcal Q$,
these brackets define a morphism
\[
 W\longrightarrow\Lie_{n-c}.
\]
By Lemma~\ref{lem:semisimple-Lie-open}, the inverse image of
the semisimple Lie locus is open in $W$.
The condition is independent of the trivialization, so
$\mathcal S_{n,c}$ is open in $U_c$ and hence in $\Leib_n$.
The characterization of semisimplicity by the canonical Lie
quotient gives the final assertion.
\end{proof}

\begin{lemma}\label{lem:finite-semisimple-Leib}
There are only finitely many isomorphism classes of semisimple
Leibniz algebras of dimension $n$.
\end{lemma}
\begin{proof}
By Levi's theorem, a semisimple left Leibniz algebra has the form
\[
 L=\mathfrak g\oplus M,\qquad
 [(x,u),(y,v)]=([x,y],x\cdot v),
\]
where $\mathfrak g$ is a semisimple Lie algebra and
$M=\operatorname{Leib}(L)$ is a completely reducible
$\mathfrak g$-module
\cite[Theorem~7.11]{Feldvoss}.

There are finitely many isomorphism classes of semisimple
Lie algebras of dimension at most $n$.
For each such $\mathfrak g$, there are only finitely many
isomorphism classes of $\mathfrak g$-modules of dimension
$n-\dim\mathfrak g$.
These data determine the displayed Leibniz product.
\end{proof}

To apply the first-cohomology criterion, we next show that
$\dim HL^1$ is locally constant on the semisimple locus.
We first give a direct proof of the description of first
cohomology in \cite[Theorem~4.5(c)]{FW}.

\begin{lemma}\label{lem:semisimple-HL1-description}
Let $\mu$ be a semisimple Leibniz law. Regard $V$ and
$\operatorname{Leib}(\mu)$ as $\mathfrak g_\mu$-modules by
left multiplication. Then
\begin{equation}\label{eq:semisimple-HL1}
 HL^1(\mu,\mu)\cong
 \Hom_{\mathfrak g_\mu}(V,\operatorname{Leib}(\mu)).
\end{equation}
\end{lemma}
\begin{proof}
The action $\bar x\cdot v=\mu(x,v)$ is well defined since
$\mu(\operatorname{Leib}(\mu),V)=0$.
Every derivation preserves $\operatorname{Leib}(\mu)$ and
induces an inner derivation on $\mathfrak g_\mu$.
Subtracting a left multiplication therefore gives a
representative of each cohomology class with image in
$\operatorname{Leib}(\mu)$.
Such a representative is unique: a left multiplication
$L_\mu(a)$ with image in $\operatorname{Leib}(\mu)$ induces
$\ad(\bar a)=0$ on $\mathfrak g_\mu$.
Since $\mathfrak g_\mu$ has zero center, $\bar a=0$ and hence
$L_\mu(a)=0$.

For a linear map $D:V\to\operatorname{Leib}(\mu)$, the
derivation identity reduces to
\[
 D\mu(x,y)=\mu(x,Dy),
\]
again because $\mu(\operatorname{Leib}(\mu),V)=0$.
This is exactly the condition that $D$ be a
$\mathfrak g_\mu$-module homomorphism, proving
\eqref{eq:semisimple-HL1}.
\end{proof}

To study the dimension of this space as $\mu$ varies, we use
the Casimir operator. For a finite-dimensional representation
$\rho:\mathfrak g\to\End(E)$ of a semisimple Lie algebra,
choose bases $x_1,\ldots,x_s$ and $x^1,\ldots,x^s$ dual
with respect to its Killing form. The operator
\[
 C_E=\sum_{i=1}^{s}\rho(x_i)\rho(x^i)
\]
is independent of the chosen bases and commutes with the
$\mathfrak g$-action. On every nontrivial irreducible module
it acts by a nonzero scalar, whereas it vanishes on trivial
modules; see \cite[Sections~22.1 and~22.3]{Humphreys}.
By complete reducibility, $C_E$ is diagonalizable and
\[
 \kerop C_E=E^{\mathfrak g},
 \qquad
 E^{\mathfrak g}=\{v\in E:\rho(x)v=0\text{ for all }x\in\mathfrak g\}.
\]
In particular, $\dim E^{\mathfrak g}$ is the multiplicity
of zero in the characteristic polynomial of $C_E$.

\begin{lemma}\label{lem:semisimple-HL1}
For each $c$, the function
\[
 \mu\longmapsto\dim HL^1(\mu,\mu)
\]
is locally constant on $\mathcal S_{n,c}$.
\end{lemma}
\begin{proof}
Restrict the bundles $\mathcal I$ and $\mathcal Q$ from
Proposition~\ref{prop:semisimple-Leib-open} to
$\mathcal S_{n,c}$, and put
\[
 \mathcal E=\Hom(\mathcal S_{n,c}\times V,\mathcal I).
\]
Its fiber at $\mu$ is
$E_\mu=\Hom(V,\operatorname{Leib}(\mu))$.
Left multiplication defines an action of $\mathcal Q$ on
both the trivial bundle and $\mathcal I$, and hence on
$\mathcal E$. On fibers this action is
\[
 (\rho_\mu(\bar x)f)(v)
 =\mu(x,f(v))-f(\mu(x,v)).
\]

Let $K_\mu$ be the Killing form of the quotient Lie algebra
$\mathfrak g_\mu$. It is nondegenerate on $\mathcal S_{n,c}$.
The Casimir operators $C_\mu$ on $E_\mu$ therefore define
a regular endomorphism of $\mathcal E$.
Indeed, in local frames the action matrices and the matrix
of $K_\mu$ have regular entries, and so does the inverse
of the latter. The coefficients of
\[
 \chi_\mu(t)=\det(t\operatorname{id}_{E_\mu}-C_\mu)
\]
are consequently regular functions on $\mathcal S_{n,c}$.
They are also invariant under change of basis, since an
algebra isomorphism conjugates the corresponding Casimir
operators.

By Lemma~\ref{lem:finite-semisimple-Leib}, only finitely
many polynomials $\chi_\mu$ occur.
The locus where $\chi_\mu$ equals any one of them is closed,
being defined by equality of coefficients. Each such locus
is also open, since its complement is a finite union of
the remaining closed loci.
Thus $\chi_\mu$ is locally constant.
By \eqref{eq:semisimple-HL1} and the Casimir property above,
$\dim HL^1(\mu,\mu)$ is the multiplicity of zero in
$\chi_\mu$. This proves the assertion.
\end{proof}

\begin{proposition}\label{prop:semisimple-degrigid}
Every semisimple Leibniz law is deg-rigid in $\Leib_n$.
\end{proposition}
\begin{proof}
Let $\mu\in\mathcal S_{n,c}$.
By Theorem~\ref{thm:leibniz},
$h(\nu)=\dim HL^1(\nu,\nu)$ is a strictly upper
semi-continuous invariant on $\Leib_n$.
Lemma~\ref{lem:semisimple-HL1} gives an open neighborhood
of $\mu$ in $\mathcal S_{n,c}$ on which $h$ is constant.
Since $\mathcal S_{n,c}$ is open in $\Leib_n$,
$\mu$ is a local minimum of $h$ on $\Leib_n$.
Theorem~\ref{thm:localmin} gives deg-rigidity.
\end{proof}

\begin{theorem}\label{thm:semisimple}
Every finite-dimensional semisimple Leibniz algebra is rigid
in the variety of Leibniz algebra laws of its dimension.
\end{theorem}
\begin{proof}
The semisimple locus is an invariant open subset consisting
of finitely many orbits, by
Proposition~\ref{prop:semisimple-Leib-open} and
Lemma~\ref{lem:finite-semisimple-Leib}.
Every point in this locus is deg-rigid by
Proposition~\ref{prop:semisimple-degrigid}.
Apply Theorem~\ref{thm:finiteorbit}.
\end{proof}

\begin{corollary}
Every finite-dimensional semisimple Lie algebra is rigid 
in the variety of Leibniz laws.
\end{corollary}
\begin{proof}
Since semisimple Lie algebras are semisimple Leibniz algebras, we can apply Theorem~\ref{thm:semisimple}.
\end{proof}

\section{Universal properties and open-orbit criteria}\label{sec:examples}

Unless otherwise specified, $G=\GL(V)$ acts by change of basis.
We use universal properties to describe open orbits by rank
conditions and to prove the vanishing of relative second cohomology.
Finally, we recover the known rigidity of Heisenberg Lie algebras
from the dimension of their center.
\subsection{Free nilpotent algebras}\label{subsec:free-nilpotent}

An algebra with a bilinear product is \emph{nilpotent of class at most
$k$} if every product of $k+1$ elements is zero, for every
parenthesization. For associative algebras this is the usual
product nilpotence; for Lie algebras it agrees with nilpotence
defined by the lower central series. The associative algebras in
this subsection are nonunital.

\begin{lemma}\label{lem:genmodsquare}
Let $(V,\mu)$ be a finite-dimensional algebra nilpotent
in the above sense. If the images of $y_1,\ldots,y_m$
span $V/\mu(V,V)$, then $y_1,\ldots,y_m$ generate
$(V,\mu)$.
\end{lemma}
\begin{proof}
Let $M$ be the subalgebra generated by the $y_i$.
For $r\geq1$, let $V^{\langle r\rangle}$ be the span
of all products with at least $r$ factors and all
parenthesizations. Any product with more than $k+1$ factors can be
viewed as a product of $k+1$ subproducts, so it also vanishes.
Thus $V^{\langle k+1\rangle}=0$.
The hypothesis says $V=M+V^{\langle2\rangle}$.
Replacing each factor in a product of length at least
$r$ by an element of $M+V^{\langle2\rangle}$ shows
\[
V^{\langle r\rangle}\subseteq
M+V^{\langle r+1\rangle},
\]
since products of elements of $M$ remain in $M$.
Iterating gives $V=M+V^{\langle k+1\rangle}=M$.
\end{proof}

\begin{definition}
Let $\A$ be a $G$-invariant closed variety of nilpotent
algebra structures on $V$, and let $X=\{x_1,\ldots,x_m\}
\subseteq V$. An algebra $\lambda\in\A$ is
\emph{free on $X$ relative to $\A$} if $X$ generates
$(V,\lambda)$ and, for every $\mu\in\A$ and every map
$X\to V$, there exists a unique algebra homomorphism
$(V,\lambda)\to(V,\mu)$ extending that map.
\end{definition}

\begin{theorem}\label{thm:free}
Let $\A$ be a closed $\GL(V)$-stable variety of nilpotent laws on
$V$. Suppose that $\lambda\in\A$ is free on
$X=\{x_1,\ldots,x_m\}$ relative to $\A$. Then
\[
\Oorb(\lambda)=
\{\mu\in\A:\dim(V/\mu(V,V))\leq m\}.
\]
In particular, $\lambda$ is rigid in $\A$.
\end{theorem}
\begin{proof}
For $\mu\in\A$, the function
$\mu\mapsto\dim\mu(V,V)$ is lower semi-continuous.
Therefore
\[
U_m=\{\mu\in\A:\dim(V/\mu(V,V))\leq m\}
\]
is open. Since $X$ generates $(V,\lambda)$,
$\lambda\in U_m$ and therefore
$\Oorb(\lambda)\subseteq U_m$.

If $\mu\in U_m$, choose elements $y_1,\ldots,y_m\in V$
whose images span $V/\mu(V,V)$. By
Lemma~\ref{lem:genmodsquare}, these elements generate
$(V,\mu)$. The universal property supplies a
surjective homomorphism
$(V,\lambda)\twoheadrightarrow(V,\mu)$ extending
$x_i\mapsto y_i$. Both algebras have dimension $n$,
so this map is an isomorphism. Thus
$U_m=\Oorb(\lambda)$ is open.
\end{proof}

Theorem~\ref{thm:free} only uses the universal property for targets
of dimension $\dim V$. We now consider an \emph{equational variety}
$\mathcal C$, that is, the class of algebras in all dimensions
satisfying a given set of identities. An algebra is \emph{relatively
free} in $\mathcal C$ if it is free on a set of generators for
targets in this class. In the next proof we use this property only
to lift the free generators to a square-zero extension $E\to F$,
where $\dim E=2\dim F$.

\begin{proposition}
\label{prop:free-relativeH2}
Let $\mathcal C$ be an equational variety of algebras with a bilinear
product, defined by multilinear identities, and let $F=(V,\mu)$ be
a finite-dimensional relatively free algebra in $\mathcal C$.
Let $I_{\mathcal C}$ be the ideal of coordinate equations obtained
from these identities on $V$. Then
\[
 H^2_{I_{\mathcal C},\GL(V)}(\mu)=0.
\]
Consequently, $F$ is rigid in the variety of $\dim V$-dimensional
laws satisfying those identities.
\end{proposition}
\begin{proof}
Take $\sigma\in Z^2_{I_{\mathcal C}}(\mu)$. On $E=V\oplus V$,
define
\begin{equation}\label{eq:free-extension}
 (x,a)*(y,b)=
 \bigl(\mu(x,y),\mu(x,b)+\mu(a,y)+\sigma(x,y)\bigr).
\end{equation}
We first check that $E$ belongs to $\mathcal C$. Let $P=0$ be
one of the defining multilinear identities. On inputs $(x_i,0)$,
the first component of $P$ is $P_\mu(x_1,\ldots,x_s)=0$ and
the second is its linearization in the direction $\sigma$, which
vanishes by the choice of $\sigma$. If exactly one input is in
$0\oplus V$, the second component is the same identity evaluated
in $F$, and the first is zero. If at least two inputs are in
$0\oplus V$, every monomial vanishes, since $0\oplus V$ is an
ideal with zero product. Multilinearity now proves $P=0$ on $E$.

The projection $\pi:E\to F$ onto the first component is an algebra
homomorphism. Choose free generators $x_1,\ldots,x_m$ of $F$.
Since $E\in\mathcal C$, the assignments $x_i\mapsto(x_i,0)$
extend to a homomorphism $s:F\to E$. The map $\pi s$ fixes the
free generators, so $\pi s=\operatorname{id}_F$. Thus
$s(x)=(x,T(x))$ for some $T\in\End(V)$.
Comparing second components in $s(\mu(x,y))=s(x)*s(y)$ gives
\[
 \sigma(x,y)=T\mu(x,y)-\mu(Tx,y)-\mu(x,Ty)
 =\delta^{\GL(V)}_\mu(T)(x,y).
\]
Hence every relative infinitesimal cocycle is a coboundary.
The final assertion follows from Theorem~\ref{thm:relativeH2}.
\end{proof}

More generally, for any law $F=(V,\mu)$ in the same class $\mathcal C$,
the quotient
$H^2_{I_{\mathcal C},\GL(V)}(\mu)$ parametrizes equivalence classes of extensions
\[
 0\longrightarrow V\longrightarrow E\longrightarrow F\longrightarrow 0
\]
in $\mathcal C$ in which the kernel has square zero and the induced
left and right actions of $F$ on $V$ are its regular actions.
Equivalences induce the identity on the kernel and on the quotient.
Indeed, a linear section identifies the product on $E$ with
\eqref{eq:free-extension}; changing the section changes $\sigma$
by a coboundary. Conversely, each cocycle gives such an extension
by the same formula. An algebra section gives the zero class.
Neither this argument nor the rank argument in Theorem~\ref{thm:free}
uses characteristic zero.

\begin{corollary}\label{cor:free-lie}
Let $F_{m,k}$ be the free nilpotent Lie algebra on $m\geq1$
generators of class at most $k\geq1$, and let $n=\dim F_{m,k}$.
Let $\Nil^{\mathrm{Lie}}_{n,k}$ denote the variety of
$n$-dimensional Lie algebra laws of nilpotency class at most $k$.
Then
\begin{equation}\label{eq:free-lie-orbit}
\Oorb(F_{m,k})=
\{\mu\in\Nil^{\mathrm{Lie}}_{n,k}:\dim(V/[V,V]_\mu)\leq m\}.
\end{equation}
In particular, $F_{m,k}$ is rigid in $\Nil^{\mathrm{Lie}}_{n,k}$.
Moreover,
\[
 H^2_{k\text{-nil}}(F_{m,k},F_{m,k})=0,
\]
where the relative cocycles satisfy the linearizations of Jacobi
and the $(k+1)$-fold bracket identity.
\end{corollary}
\begin{proof}
The quotient of the free Lie algebra on $m$ generators by
the $(k+1)$-st term of its lower central series is free in the
class of Lie algebras of nilpotency class at most $k$.
Theorem~\ref{thm:free} therefore gives \eqref{eq:free-lie-orbit}.
Since the Lie and nilpotency identities can be written as
multilinear identities in characteristic zero,
Proposition~\ref{prop:free-relativeH2} gives the vanishing.
\end{proof}

The rigidity and relative vanishing in
Corollary~\ref{cor:free-lie} are known. Theorem~1 of
Bahturin--Pagon--Zaicev \cite{BPZ} treats relatively free Lie
algebras over a commutative ring with unit, in varieties defined
by multihomogeneous identities, without assuming finite dimension
or nilpotence. It states that a $2$-cocycle whose associated
deformation remains in the variety is a coboundary. Although the
theorem is stated for a deformation in the variety, the proof uses
only the linearized identities to show that the recursively defined
correcting map respects the relations; see \cite[pp.~3719--3720,
equations~(1)--(2)]{BPZ}. The same argument therefore applies to an
infinitesimal deformation satisfying those identities and gives the
relative vanishing above. The proof of \cite[Theorem~4.3]{BST} establishes
$H^2_{k\text{-nil}}(F_{m,k},F_{m,k})=0$ by a recursive construction.

Proposition~\ref{prop:free-relativeH2} recovers this vanishing by
splitting an extension in the equational variety. Theorem~\ref{thm:free}
gives the explicit rank description of the orbit. These two uses
of the universal property apply equally to the associative and
commutative associative examples below.

Theorems~2 and~3 of \cite{BPZ} also extend formal rigidity to certain
larger commutator varieties under trivial-center or trivial-centralizer
hypotheses. These hypotheses exclude nonzero nilpotent algebras,
so those extensions do not assert rigidity of $F_{m,k}$ after
removing its nilpotency bound.

\subsection{Truncated tensor algebras}

Truncated tensor algebras are the associative analogues of free
nilpotent Lie algebras. We apply the preceding results to describe their
open orbits and prove relative second-cohomology vanishing, with the
unit and augmentation fixed and a prescribed nilpotency bound on the
augmentation ideal. We also show that this bound is essential: removing
it allows nontrivial deformations.

Let $E$ have dimension $r\geq1$ and let $N\geq2$. Write
\[
A_N(E)=T(E)/(E^{\otimes N})=\K1\oplus J,
\qquad J=\bigoplus_{d=1}^{N-1}E^{\otimes d},
\]
where $(E^{\otimes N})$ denotes the two-sided ideal generated by
$E^{\otimes N}$, and multiplication is tensor concatenation truncated
in degree $N$. The ideal $J$ is the kernel of the canonical augmentation
$A_N(E)\to\K$ and satisfies $J^N=0$.

\begin{corollary}\label{cor:free-associative}
Put $D=\sum_{d=1}^{N-1}r^d$, and let
$\Nil^{\mathrm{ass}}_{D,N-1}$ be the variety of associative laws on
the vector space $J$ satisfying $J_\mu^N=0$. Then
\begin{equation}\label{eq:tensor-orbit}
\Oorb(J)=
\{\mu\in\Nil^{\mathrm{ass}}_{D,N-1}:
\dim(J/J_\mu^2)\leq r\}.
\end{equation}
If $I_N$ is the ideal generated by the associativity and $N$-fold
product equations, then
\[
 H^2_{I_N,\GL(J)}(J)=0.
\]
In particular, $J$ is rigid in this variety. Equivalently, $A_N(E)$
is rigid among augmented unital associative laws on $\K1\oplus J$
with fixed unit and augmentation and with augmentation ideal
satisfying $J^N=0$.
\end{corollary}
\begin{proof}
The algebra $J$ is free on $E$ among nonunital associative algebras
satisfying the identity $x_1\cdots x_N=0$.
Theorem~\ref{thm:free}, with $k=N-1$, gives
\eqref{eq:tensor-orbit}, and Proposition~\ref{prop:free-relativeH2}
gives the relative vanishing. Adjoining a unit identifies the variety in
the statement with the variety of augmented laws via
\[
(a,x)(b,y)=(ab,ay+bx+\mu(x,y)).
\]
The linear group preserving the unit and augmentation is
$\GL(J)$, so this identification also preserves orbits and their
openness.
\end{proof}

The same application of Theorem~\ref{thm:free} proves rigidity of
$\bigoplus_{d=1}^{N-1}\operatorname{Sym}^d(E)$ among commutative
associative laws of the same dimension satisfying the same nilpotency
bound; adjoining a unit gives the corresponding augmented statement.
Proposition~\ref{prop:free-relativeH2} also gives relative
infinitesimal vanishing for the linearizations of commutativity,
associativity, and the $N$-fold product identity.

The nilpotency condition is essential. The ordinary second Hochschild
cohomology of $A_N(E)$ is nonzero; see \cite{ACT}.
Moreover, Cibils' criterion for truncated quiver algebras
\cite[Theorem~5.1]{Cibils}, recalled in \cite{CT}, requires the
quiver to have no loops. Since $A_N(E)$ corresponds to one vertex
with $r$ loops, it fails that criterion for every $N\geq2$.

For completeness, unrestricted nonrigidity can also be seen directly
on the fixed basis of words of length less than $N$. Choose a basis
$x_1,\ldots,x_r$ of $E$. Keep $1$ as unit and define products of
nonempty basis words $u,v$ by
\[
u*_t v=
\begin{cases}
uv,& |u|+|v|<N,\\
t^{|u|+|v|-N+1}x_1^{N-1},&
u,v\text{ are powers of }x_1,\ |u|+|v|\geq N,\\
0,&\text{otherwise}.
\end{cases}
\]
This product is associative. For powers of $x_1$, use the relation
$x_1^N=t x_1^{N-1}$. For a triple involving another letter, both
parenthesizations give the concatenation if its length is less than
$N$, and zero otherwise. The structure constants are polynomial in
$t$, with the original law at $t=0$. For $t\ne0$,
$t^{1-N}x_1^{N-1}$ is a nontrivial idempotent, whereas $A_N(E)$
is local. All nonzero fibers are isomorphic: the linear map
\[
 F_t(1)=1,\qquad F_t(w)=t^{|w|}w
\]
satisfies $F_t(u*_t v)=F_t(u)*_1F_t(v)$ for every pair of
basis words. Hence the original algebra is a proper degeneration
of the fiber at $t=1$. It is therefore not deg-rigid, and in
particular not rigid, in the full associative variety. The same
conclusion holds with the unit and augmentation fixed. The family
preserves both, but its nonzero fibers violate $J^N=0$.

The rank argument also gives an example in positive characteristic.
Suppose that $\K$ is algebraically closed of characteristic $p>0$.
Let $q=p^e$ with $e\geq1$, and put
\[
 B=\K[x_1,\ldots,x_r]/(x_1^q,\ldots,x_r^q),\qquad r\geq1.
\]
Fix a unit and an augmentation on a vector space of dimension $q^r$.
Consider the variety of commutative associative local laws $A$ on
this space for which $u^q=0$ for every $u$ in the augmentation ideal
$M_A$. By Frobenius it suffices to impose the identity on a basis of
$M_A$. The algebra $B$ satisfies it, and the classes of
$x_1,\ldots,x_r$ form a basis of $M_B/M_B^2$. We claim that
\[
 \Oorb(B)=\{A:\dim(M_A/M_A^2)\leq r\},
\]
where changes of basis preserve the unit and the augmentation.
Indeed, choose $r$ elements of $M_A$ whose classes span $M_A/M_A^2$.
They generate $A$ as a unital algebra since $M_A$ is nilpotent.
Their $q$-th powers vanish, so they define a surjection $B\to A$,
which is an isomorphism by equality of dimensions. The rank condition is
open by lower semi-continuity of the rank of multiplication on $M_A$.
Hence $B$ is rigid in this variety.
Here the identity is $u^q=0$ for each $u\in M_A$; it need not
imply $M_A^q=0$. For instance, if $r\geq2$, then
$x_1^{q-1}x_2\ne0$ in $B$.
\subsection{Truncated quiver algebras}

The same arguments extend to truncated path algebras of finite quivers.
With the vertex algebra, the augmentation, the bimodule structure on the
augmentation ideal, and its nilpotency bound fixed, we obtain relative
rigidity and vanishing of the corresponding second cohomology. These
conclusions hold for every finite quiver, including those with loops or
oriented cycles.

Let $S=\bigoplus_{i=1}^{q}\K e_i\simeq\K^q$, with its
standard orthogonal idempotents, and let $M$ be a finite-dimensional
$S$-bimodule. Set
\[
R=\bigoplus_{d=1}^{N-1}M^{\otimes_S d},\qquad
A_N(S,M)=S\oplus R=T_S(M)/(M^{\otimes_S N}),
\]
and let $\lambda$ denote the truncated multiplication on $R$.
Write $R_{ij}=e_iRe_j$ and $m_{ij}=\dim e_iMe_j$.

Let $\X_N(S,R)$ be the closed variety of associative
multiplications
\[
\mu\in\Hom_{S\text{-}S}(R\otimes_S R,R)
\quad\text{such that}\quad R_\mu^N=0.
\]
The group
\[
G_S=\operatorname{Aut}_{S\text{-}S}(R)
\simeq\prod_{i,j}\GL(R_{ij})
\]
acts by change of basis. Equivalently, $\X_N(S,R)$ parametrizes
split augmented unital $S$-algebra laws on $S\oplus R$, with the
inclusion of $S$, the projection onto $S$, and the $S$-bimodule
structure on $R$ fixed, and with augmentation ideal satisfying
$R^N=0$. The associated product is
$(s,x)(s',y)=(ss',sy+xs'+\mu(x,y))$.

\begin{proposition}
\label{prop:quiver-rigidity}
With the preceding notation,
\begin{equation}\label{eq:quiver-orbit}
G_S\cdot\lambda=
\{\mu\in\X_N(S,R):
\dim e_i(R/R_\mu^2)e_j\leq m_{ij}\text{ for all }i,j\}.
\end{equation}
In particular, $\lambda$ is rigid in $\X_N(S,R)$.
\end{proposition}
\begin{proof}
For each $i,j$, the component $e_iR_\mu^2e_j$ is the image of
\[
\bigoplus_{\ell=1}^{q}R_{i\ell}\otimes_\K R_{\ell j}
\longrightarrow R_{ij},\qquad
(x_\ell\otimes y_\ell)_\ell\longmapsto
\sum_\ell\mu(x_\ell,y_\ell).
\]
Its rank is lower semi-continuous, so all inequalities on the
right-hand side of \eqref{eq:quiver-orbit} define an open set $U$.
Since $R/R_\lambda^2\simeq M$ as $S$-bimodules,
$G_S\cdot\lambda\subseteq U$.

For $\mu\in U$, the componentwise dimension inequalities give a
surjective $S$-bimodule map $M\twoheadrightarrow R/R_\mu^2$.
Choosing lifts in each $R_{ij}$ gives an $S$-bimodule map
$f:M\to R$. The image of $f$ spans $R/R_\mu^2$, so
Lemma~\ref{lem:genmodsquare} and $R_\mu^N=0$ imply that it
generates $R_\mu$. The universal property of the tensor algebra
extends $f$ to an augmented $S$-algebra homomorphism
$T_S(M)\to S\oplus R_\mu$. It factors through $A_N(S,M)$
because $R_\mu^N=0$. Its restriction gives a surjective
$S$-bilinear algebra homomorphism
$(R,\lambda)\twoheadrightarrow(R,\mu)$. Equal dimensions make
this map an isomorphism belonging to $G_S$. Hence
$U=G_S\cdot\lambda$, proving the assertion.
\end{proof}

Let $I_{S,N}$ be the ideal of equations for balanced $S$-bilinear
products on $R$, associativity, and $R^N=0$, regarded as equations
in $\Hom_\K(R\otimes_\K R,R)$.

\begin{corollary}
\label{cor:quiver-H2}
For the truncated multiplication $\lambda$ on $R$,
\[
 H^2_{I_{S,N},G_S}(\lambda)=0.
\]
\end{corollary}
\begin{proof}
Take $\sigma\in Z^2_{I_{S,N}}(\lambda)$. The linear equations
for balanced $S$-bilinear products imply that $\sigma$ is itself
such a product. Give $E=R\oplus R$ its diagonal $S$-bimodule
structure and the multiplication \eqref{eq:free-extension}, with
$\mu=\lambda$. The verification in
Proposition~\ref{prop:free-relativeH2} shows that $E$ is associative
and satisfies $E^N=0$. Its product is balanced and $S$-bilinear,
so $S\oplus E$ is an augmented $S$-algebra.

The $S$-bimodule map $M\to E$, $m\mapsto(m,0)$, extends to
an augmented $S$-algebra homomorphism $T_S(M)\to S\oplus E$.
Since $E^N=0$, it factors through $A_N(S,M)$. Restricting to
the augmentation ideals gives an $S$-bilinear algebra homomorphism
$s:(R,\lambda)\to E$. The projection $\pi:E\to R$ satisfies
$\pi s=\operatorname{id}_R$, since it fixes the generators $M$.
Thus $s(x)=(x,Tx)$ with
$T\in\End_{S\text{-}S}(R)=\operatorname{Lie}(G_S)$. As in
\eqref{eq:free-extension}, the homomorphism condition gives
$\sigma=\delta^{G_S}_\lambda(T)$. Hence the quotient vanishes.
\end{proof}

For a finite quiver $Q$, take $S=\K Q_0$ and $M=\K Q_1$, with
the natural bimodule structure given by the endpoints of each arrow.
Then $T_S(M)\simeq\K Q$, and $A_N(S,M)$ is the truncated
quiver algebra $\K Q/I_Q^N$, where $I_Q$ is the arrow ideal.
Thus Proposition~\ref{prop:quiver-rigidity} and
Corollary~\ref{cor:quiver-H2} apply to every finite quiver,
including those with loops or oriented cycles. The case of
one vertex recovers Corollary~\ref{cor:free-associative}.

Cibils \cite{Cibils} characterizes unrestricted formal rigidity of
truncated quiver algebras by the vanishing of $HH^2$, equivalently
by combinatorial conditions on the quiver. Cagliero--Tirao \cite{CT}
characterize quivers for which every truncation is rigid, using
parallel paths, the condensed quiver, and the quiver of beads.
For the algebras satisfying their vanishing conditions, the
open-orbit consequence also follows from
Corollary~\ref{cor:classicalH2}.
Proposition~\ref{prop:quiver-rigidity} concerns the specified
variety of split augmented laws and uses only componentwise
semicontinuity and the tensor universal property. In particular,
its relative rigidity conclusion holds without the combinatorial
conditions required for unrestricted rigidity.

\subsection{Heisenberg Lie algebras}

The following rigidity result is known; see
\cite[Theorem~5.3]{BST}. We recover it from the dimension of
the center and the classification of alternating forms.

For $m\geq1$ let $\hm_m$ be the $(2m+1)$-dimensional
Heisenberg Lie algebra with basis
$x_1,y_1,\ldots,x_m,y_m,z$ and nonzero brackets
$[x_i,y_i]=z$.
Let $\Nil^{\mathrm{Lie}}_{2m+1,2}$ be the variety of
$(2m+1)$-dimensional \emph{Lie} algebra laws that are
nilpotent of class at most two.

\begin{theorem}\label{thm:Heisenberg}
The orbit of $\hm_m$ is open in
$\Nil^{\mathrm{Lie}}_{2m+1,2}$. Equivalently, the
Heisenberg Lie algebra is rigid in the variety of Lie algebras
of its dimension and of nilpotency class at most two.
\end{theorem}
\begin{proof}
Since the dimension of the center is upper
semi-continuous, the subset
\[
U=\{\mu\in\Nil^{\mathrm{Lie}}_{2m+1,2}:
\dim Z(\mu)\leq1\}
\]
is open. It contains $\hm_m$.

Take $\mu\in U$. Two-step nilpotence gives
$\mu(V,V)\subseteq Z(\mu)$. If the product were zero,
then $\dim Z(\mu)=2m+1>1$, a contradiction.
Consequently,
\[
\mu(V,V)=Z(\mu),\qquad \dim Z(\mu)=1.
\]
The product induces an alternating bilinear form
\[
\overline\mu:(V/Z(\mu))\times(V/Z(\mu))
\longrightarrow Z(\mu).
\]
This form is nondegenerate: a vector in its radical
would have a representative commuting with all of $V$,
hence belonging to $Z(\mu)$. Since $V/Z(\mu)$ has
dimension $2m$, the classification of nondegenerate
alternating forms over $\K$ shows that $(V,\mu)$ is
isomorphic to $\hm_m$. Thus $U=\Oorb(\hm_m)$.
\end{proof}

\section*{Acknowledgments}
The second author was supported by CONICET. AI tools were used for proofreading and to improve the exposition. The proofs of Lemmas 5.10 and 5.11, as well as some minor arguments, were suggested by ChatGPT (OpenAI). The suggested arguments were independently verified by the authors.

\enlargethispage{3\baselineskip}

\end{document}